\documentclass[11pt]{amsart}
\usepackage[T1]{fontenc}
\usepackage[utf8]{inputenc}
\usepackage[english]{babel}
\usepackage{amssymb,mathtools}
\mathtoolsset{showonlyrefs}
\usepackage{microtype}
\usepackage[shortlabels]{enumitem}
\usepackage[colorlinks=true,linkcolor=blue,citecolor=blue,urlcolor=blue]{hyperref}
\AddToHook{begindocument/end}{\NewCommandCopy\MTeqref\eqref\DeclareRobustCommand\eqref[1]{\MTeqref{#1}}}

\numberwithin{equation}{section}

\theoremstyle{plain}
\newtheorem{theorem}{Theorem}
\newtheorem{lemma}{Lemma}
\newtheorem{corollary}{Corollary}

\begin{document}

\title{The kernel of a factor representation need~not be primitive}

\author{Ilnur Baibulov}
\address{Saint Petersburg University, 7/9 Universitetskaya nab., St.~Petersburg, 199034 Russia}
\email{i.v.baibulov@gmail.com}



\begin{abstract}
We construct a nonseparable unital AF-algebra with a faithful tracial state. The Gelfand--Naimark--Segal representation induced by this trace is faithful and generates a type \(\mathrm{II}_1\) factor, whereas every irreducible representation of the algebra has nonzero kernel.
\end{abstract}

\maketitle

\section{Introduction}\label{sec:intro}

A representation of a \(C^*\)-algebra \(\mathcal{A}\) is called a \emph{factor representation} if the von Neumann algebra it generates is a factor, that is, has scalar center.
We write \(\operatorname{Fac}\mathcal{A}\) for the set of kernels of nonzero factor representations and \(\operatorname{Prime}\mathcal{A}\) for the set of closed two-sided prime ideals.
The set \(\operatorname{Prim}\mathcal{A}\) of primitive ideals consists of the kernels of nonzero irreducible representations.
The von Neumann algebra generated by a nonzero irreducible representation on \(\mathcal{H}\) is the type \(\mathrm{I}\) factor \(\mathcal{B}(\mathcal{H})\).
The kernel of every nonzero factor representation is a closed two-sided prime ideal \cite[5.7.6(b),~(d)]{Dixm1977}, \cite[II.6.1.11]{Blac2006}.
Thus
\[
\operatorname{Prim}\mathcal{A} \subseteq \operatorname{Fac}\mathcal{A} \subseteq \operatorname{Prime}\mathcal{A}.
\]
Kaplansky proved that \(\operatorname{Prime}\mathcal{A} = \operatorname{Prim}\mathcal{A}\) for GCR \(C^*\)-algebras \cite[Theorem~7.4, Lemma~7.4, and the remark after Lemma~4.1]{Kapl1951}.
Dixmier established the same equality for separable \(C^*\)-algebras \cite[Corollaire~1]{Dixm1960a}.
He asked whether the separability assumption could be omitted \cite[3.9.1(c)]{Dixm1977}.
In 2003 Weaver answered Dixmier's question in the negative \cite{Weav2003}.
He constructed a prime, nonprimitive \(C^*\)-algebra, that is, one whose zero ideal is prime but not primitive.
Katsura subsequently constructed nonseparable AF-algebras with this property \cite[Theorem~7]{Kats2006a}, \cite[Propositions~13.4 and~13.7]{Kats2006}.
Abrams and Tomforde found classes of prime, nonprimitive graph \(C^*\)-algebras \cite[Section~4]{Abra.Tomf2014}.

None of the prime, nonprimitive algebras just mentioned admits a faithful cyclic representation \cite[Lemma~2]{Weav2003}, \cite[proof of Proposition~31]{Kats2006a}, \cite[Remark~13.5]{Kats2006}, \cite[Corollary~3.9]{Abra.Tomf2014}.
Since every nonzero factor representation has a cyclic subrepresentation with the same kernel \cite[5.2.6, 2.2.7, and~5.7.6(a),~(b)]{Dixm1977}, the zero ideal of each of these algebras, although prime, cannot be the kernel of a factor representation.
These examples therefore leave open the question whether the kernel of every nonzero factor representation is primitive~\cite[II.6.5.2]{Blac2006}.
We answer this question in the negative within the class of AF-algebras.
Here, following \cite[Definition~1]{Kats2006a}, we call a \(C^*\)-algebra an \emph{AF-algebra} if it is the norm closure of a directed union of finite-dimensional \(C^*\)-subalgebras.

\begin{theorem}\label{thm:main}
There is a unital AF-algebra \(\mathcal{A}\) with \(\{0\} \in \operatorname{Fac}\mathcal{A} \setminus \operatorname{Prim}\mathcal{A}\).
\end{theorem}

Theorem~\ref{thm:main} also answers two related questions in the negative.
Katsura asked whether every prime \(C^*\)-algebra admitting a faithful cyclic representation is primitive \cite[Problem~13.6]{Kats2006}.
Abrams and Tomforde asked the same question under the weaker assumption that the algebra admits a faithful countably generated representation \cite[Definition~2.23 and Remark~3.10]{Abra.Tomf2014}.

\begin{corollary}\label{cor:cyclic}
There exists a prime unital AF-algebra that is not primitive and admits a faithful cyclic representation.
\end{corollary}

\begin{proof}
The zero ideal of the algebra in Theorem~\ref{thm:main} is prime but not primitive. A faithful factor representation of this algebra has a cyclic subrepresentation with the same kernel \cite[5.2.6, 2.2.7, and~5.7.6(a),~(b)]{Dixm1977}.
\end{proof}

Let us outline the proof of Theorem~\ref{thm:main}.
We begin by constructing a nonseparable \(C^*\)-algebra \(B\) with a faithful factor representation.
Let \(\omega_1\) be the first uncountable ordinal.
We form the infinite \(C^*\)-tensor product of copies of \(M_2(\mathbb{C})\) indexed by \(\omega_1\),
\[
B = \bigotimes_{\alpha<\omega_1} M_2(\mathbb{C}).
\]
The product of the normalized matrix traces defines a tracial state \(\tau\) on \(B\).
As we shall see in Section~\ref{sec:algebra}, the Gelfand--Naimark--Segal (GNS) representation of \(B\) induced by \(\tau\) is faithful.
We identify \(B\) with its image in \(\mathcal{B}(\mathcal{H}_\tau)\), where \(\mathcal{H}_\tau\) is the Hilbert space of this representation.
The weak operator closure \(B''\) is the von Neumann tensor product of the copies of \(M_2(\mathbb{C})\) with respect to their normalized traces \cite[III.3.1.2]{Blac2006}.
This tensor product is a factor of type \(\mathrm{II}_1\) \cite[III.3.1.3--III.3.1.5]{Blac2006}, so the GNS representation of \(B\) is a faithful factor representation.

To obtain an algebra with no faithful irreducible representation, we shall enlarge \(B\) by adjoining certain abelian von Neumann subalgebras of \(B''\), defined as follows.
Let \(\sigma_1,\sigma_2,\sigma_3\in M_2(\mathbb{C})\) be the three Pauli matrices.
For each \(\alpha<\omega_1\) and \(j\in\{1,2,3\}\), denote by \(\sigma_j^{(\alpha)}\in B\) the element obtained by placing \(\sigma_j\) in the \(\alpha\)-th tensor factor and \(1\) in every other factor.
Let \(\mathcal{S}\) be the family of all subsets of \(\omega_1\) of order type \(\omega\), that is, sets of the form \(\{\alpha_n\in\omega_1:n\in\mathbb{N}\}\) with \(\alpha_n<\alpha_{n+1}\) for every \(n\) (here and throughout, \(\mathbb{N}:=\{1,2,\dots\}\)).
Given \(S\in\mathcal{S}\), we call a map \(g_S\colon S\to\{1,2,3\}\) a \emph{labeling} of \(S\).
For a fixed labeling \(g_S\), to each \(\alpha\in S\) we assign the element \(\sigma_{g_S(\alpha)}^{(\alpha)}\in B\).
The elements \(\sigma_{g_S(\alpha)}^{(\alpha)}\) (\(\alpha\in S\)) generate a von Neumann subalgebra \(D_S\) of \(B''\).
Choosing a labeling \(g_S\) for every \(S\in\mathcal{S}\), we let \(A\) be the \(C^*\)-subalgebra of \(B''\) generated by \(B\) and the algebras \(D_S\).
For every family of labelings we have \(B\subseteq A\subseteq B''\), so the weak operator closure of \(A\) is \(B''\).
Thus the inclusion of \(A\) in \(\mathcal{B}(\mathcal{H}_\tau)\) is a faithful factor representation of \(A\).

To rule out the existence of a faithful irreducible representation of \(A\), we impose two combinatorial conditions on the labelings.
In Section~\ref{sec:af} we shall state the first condition, (C1), and also show that it alone suffices for \(A\) to be an AF-algebra.
Given a faithful irreducible representation \(\pi\) of \(A\), in Section~\ref{sec:normalizers} we shall prove that under condition~(C1) the restriction \(\pi|_B\) is irreducible.
In Section~\ref{sec:irred} we shall state the second condition, (C2), and use it to contradict the irreducibility of \(\pi|_B\), showing that every irreducible representation of \(A\) has nonzero kernel.
Finally, in Section~\ref{sec:comb} we shall construct a family of labelings satisfying conditions~(C1) and~(C2) and complete the proof of Theorem~\ref{thm:main}.

\medskip
\noindent\textbf{Formal verification.}
Theorem~\ref{thm:main} has been formally verified in Lean~4 using Mathlib. The formalization is available at \url{https://github.com/ilnur-baibulov/fac-prim}.

\medskip
\noindent\textbf{AI disclosure.}
In early September 2026, using OpenAI's GPT-6 Astra, the author obtained an unpublished construction of an algebra as in Theorem~\ref{thm:main} assuming the continuum hypothesis~(CH). In December 2026, OpenAI's GPT-6.3 Astra produced a proof in ZFC from the single prompt below.
\begin{quote}
Does there exist a \(C^*\)-algebra in which the kernel of a factor representation is not primitive? (Such an algebra is known to exist under CH, but do not use CH~--- either construct one in ZFC, or prove that its non-existence is consistent with ZFC.)
\end{quote}
The present paper is an expanded and reorganized exposition of the resulting proof. Large language models also carried out the Lean~4 formalization and were used in preparing the manuscript, including simplifying arguments, searching the literature, and editing. The author takes full responsibility for the final text.

\medskip
\noindent\textbf{Acknowledgements.}
The author thanks Yury Belousov for his help at the start of this work.

\section{The algebra \texorpdfstring{\(A\)}{A} and its factor representation}\label{sec:algebra}

Let \(\omega_1\) be the first uncountable ordinal, viewed as the well-ordered set of all countable ordinals. For each finite subset \(F \subset \omega_1\), put \(B_F := \bigotimes_{\alpha \in F} M_2(\mathbb{C}) \cong M_{2^{|F|}}(\mathbb{C})\) (with \(B_\varnothing := \mathbb{C}\)) and \(\tau_F := \bigotimes_{\alpha \in F} \operatorname{tr}_2\), where \(\operatorname{tr}_2\) is the normalized trace on \(M_2(\mathbb{C})\). Under the isomorphism \(B_F \cong M_{2^{|F|}}(\mathbb{C})\), the functional \(\tau_F\) corresponds to the normalized matrix trace and is therefore a faithful tracial state on \(B_F\).

For finite subsets \(F \subseteq G\) of \(\omega_1\), identifying \(B_G\) with \(B_F \otimes B_{G \setminus F}\) defines a unital embedding \(B_F \hookrightarrow B_G\), \(x \mapsto x \otimes 1\). Since an injective \(*\)-homomorphism between \(C^*\)-algebras is isometric, the operator norms on the algebras \(B_F\) coincide under these embeddings and define a norm on the directed union \(\bigcup_F B_F\). The completion of \(\bigcup_F B_F\) is the infinite \(C^*\)-tensor product \(B\) \cite[II.9.8.1]{Blac2006}. Each \(B_F\) is a unital \(C^*\)-subalgebra of \(B\).
For \(F \subseteq G\) we have \(\tau_G|_{B_F} = \tau_F\).
Because any two elements of \(\bigcup_F B_F\) lie in a common \(B_G\), the traces \(\tau_F\) induce a positive tracial functional on \(\bigcup_F B_F\).
This functional has norm one and hence extends by continuity to a tracial state \(\tau\) on \(B\).

Let \(\pi_\tau\colon B\to\mathcal B(\mathcal H_\tau)\) be the GNS representation induced by \(\tau\), with cyclic unit vector \(\Omega\).
For every finite \(F\subset\omega_1\) and every nonzero \(x\in B_F\) we have
\[
\|\pi_\tau(x)\Omega\|^2=\tau(x^*x)=\tau_F(x^*x)>0,
\]
since \(\tau_F\) is faithful.
Thus \(\pi_\tau\) is injective and hence isometric on each \(B_F\).
Since \(\bigcup_F B_F\) is norm-dense in \(B\), the representation \(\pi_\tau\) is isometric on \(B\) and therefore faithful.
We identify \(B\) with its image in \(\mathcal B(\mathcal H_\tau)\).

By von Neumann's bicommutant theorem, \(B''\) is the weak operator closure of \(B\).
Since \(\tau\) is the product of the normalized matrix traces, \(B''\) is the von Neumann tensor product of the copies of \(M_2(\mathbb C)\) with respect to these traces \cite[III.3.1.2]{Blac2006}.
It is therefore a factor of type \(\mathrm{II}_1\) \cite[III.3.1.3--III.3.1.5]{Blac2006}.
We extend \(\tau\) to \(B''\) by setting \(\tau(y):=\langle y\Omega,\Omega\rangle\) for \(y\in B''\).
By \cite[III.3.1.2]{Blac2006}, this extension is a faithful tracial state.

We shall obtain \(A\) by adjoining to \(B\) certain abelian von Neumann subalgebras of \(B''\).
Consider the Pauli matrices
\[
\sigma_1 := \begin{pmatrix} 0 & 1 \\ 1 & 0 \end{pmatrix}, \qquad \sigma_2 := \begin{pmatrix} 0 & -i \\ i & 0 \end{pmatrix}, \qquad \sigma_3 := \begin{pmatrix} 1 & 0 \\ 0 & -1 \end{pmatrix}.
\]
The Pauli matrices are self-adjoint, pairwise anticommuting unitaries of trace zero and together with the identity matrix \(1\) form a basis of \(M_2(\mathbb C)\).
For \(\alpha<\omega_1\) and \(j\in\{1,2,3\}\), denote by \(\sigma_j^{(\alpha)}\in B\) the element obtained by placing \(\sigma_j\) in the \(\alpha\)-th tensor factor and \(1\) in every other factor.
For distinct \(\alpha,\beta<\omega_1\), the tensor factors \(B_{\{\alpha\}}\) and \(B_{\{\beta\}}\) correspond to \(M_2(\mathbb C)\otimes 1\) and \(1\otimes M_2(\mathbb C)\), respectively, in \(B_{\{\alpha,\beta\}}\), so elements in distinct tensor factors commute.

Let \(\mathcal S\) be the family of all subsets of \(\omega_1\) of order type \(\omega\), that is, those admitting a strictly increasing enumeration \((\alpha_n)_{n\in\mathbb N}\).
For each \(S\in\mathcal S\) fix a labeling \(g_S\colon S\to\{1,2,3\}\).
Let \(D_S\) be the weak operator closure of the \(C^*\)-subalgebra of \(B\) generated by the elements \(\sigma_{g_S(\alpha)}^{(\alpha)}\) (\(\alpha\in S\)).
Since these elements are self-adjoint and lie in distinct tensor factors, \(D_S\) is an abelian von Neumann subalgebra of \(B''\).
We put
\[
A:=C^*\!\Big(B\cup\bigcup_{S\in\mathcal S}D_S\Big),
\]
where \(C^*(X)\) denotes the unital \(C^*\)-subalgebra of \(B''\) generated by \(X\).

\begin{lemma}\label{lem:factor}
For every choice of the labelings \(g_S\), the restriction \(\tau|_A\) is a faithful tracial state.
The GNS representation induced by \(\tau|_A\) is faithful and generates a factor of type \(\mathrm{II}_1\).
\end{lemma}

\begin{proof}
Since \(B\subseteq A\subseteq B''\), the weak operator closure of \(A\) is \(B''\).
The vector \(\Omega\) is cyclic for \(A\), since \(A\Omega\) contains the dense subspace \(B\Omega\).
The corresponding vector state is the restriction to \(A\) of the faithful tracial state \(\tau\) on \(B''\).
By uniqueness of the GNS construction \cite[2.4.1(ii)]{Dixm1977}, the GNS representation induced by \(\tau|_A\) is unitarily equivalent to the inclusion \(A\hookrightarrow\mathcal B(\mathcal H_\tau)\).
\end{proof}

\emph{Remark.}
For every \(S\in\mathcal S\) and every labeling \(g_S\), we have \(D_S\not\subseteq B\).
Indeed, \(D_S\) contains a projection of trace \(1/3\), whereas every projection in \(B\) has dyadic trace.
To see this, let \((\alpha_n)_{n\in\mathbb N}\) be the increasing enumeration of \(S\), and for each \(n\) let \(e_n\in D_S\) be the spectral projection of \(\sigma_{g_S(\alpha_n)}^{(\alpha_n)}\) for the eigenvalue \(1\).
Put
\[
p_n:=e_n\prod_{k<n}(1-e_k) \qquad (n\in\mathbb N),
\]
where the empty product is \(1\).
Since the projections \(e_n\) commute, the elements \(p_n\) are mutually orthogonal projections in \(D_S\).
Moreover, the projections \(e_n\) lie in distinct tensor factors and have trace \(1/2\), so \(\tau(p_n)=2^{-n}\).
The series \(\sum_{m\geq1}p_{2m}\) converges strongly to a projection \(p\in D_S\), and
\[
\tau(p)=\langle p\Omega,\Omega\rangle
=\sum_{m\geq1}\langle p_{2m}\Omega,\Omega\rangle
=\sum_{m\geq1}\tau(p_{2m})
=\sum_{m\geq1}4^{-m}=\frac13.
\]

Now let \(r\) be a projection in \(B\).
By density of \(\bigcup_F B_F\), we can choose a finite \(F\subset\omega_1\) and a self-adjoint \(x\in B_F\) with \(\|r-x\|<1/2\).
Since \(0\leq r\leq1\), the eigenvalues of \(x\) lie in \([-1/2,3/2]\).
Replacing each eigenvalue below \(1/2\) by \(0\) and each remaining eigenvalue by \(1\), we obtain a projection \(q\in B_F\) with \(\|x-q\|\leq1/2\).
Thus \(\|r-q\|<1\), so \(r\) and \(q\) are unitarily equivalent in \(B\) \cite[II.3.3.5]{Blac2006}.
Consequently \(\tau(r)=\tau_F(q)=k/2^{|F|}\), where \(k\) is the rank of \(q\) in \(M_{2^{|F|}}(\mathbb C)\).

\section{Condition~(C1) and the AF structure of \texorpdfstring{\(A\)}{A}}\label{sec:af}

Consider the following condition on the labelings \(g_S\).\nopagebreak
\begin{itemize}[leftmargin=*,align=left]
\item[\textup{\textbf{(C1)}}] For all \(S,T\in\mathcal S\), the labelings \(g_S\) and \(g_T\) differ at only finitely many indices in \(S\cap T\).
\end{itemize}
To prove that \(A\) is an AF-algebra under condition~(C1), we shall approximate it by the \(C^*\)-subalgebras obtained by adjoining to the algebras \(B_F\) of Section~\ref{sec:algebra} finitely many projections from the algebras \(D_S\), and show that these subalgebras are finite-dimensional.
We start by describing the projections of each \(D_S\).

For \(S\in\mathcal S\) and a finite set \(F\subset\omega_1\), let \(D_{S,F}\) be the von Neumann algebra generated by the elements \(\sigma_{g_S(\alpha)}^{(\alpha)}\) with \(\alpha\in S\setminus F\).

\begin{lemma}\label{lem:split}
For every \(S\in\mathcal S\) and every finite \(F\subset\omega_1\), each \(x\in D_S\) is a finite sum of terms of the form \(bd\), where \(b\in B_F\) and \(d\in D_{S,F}\).
If \(x\) is a projection, the factors \(b\) and \(d\) can be chosen to be projections.
\end{lemma}

\begin{proof}
If \(S\cap F=\varnothing\), take \(b=1\) and \(d=x\).
Otherwise fix \(\alpha\in S\cap F\) and put \(s_\beta:=\sigma_{g_S(\beta)}^{(\beta)}\) for \(\beta\in S\).
Since \(s_\alpha\) is a self-adjoint unitary, the elements \(e_\pm:=(1\pm s_\alpha)/2\) are projections satisfying \(e_+e_-=0\) and \(e_++e_-=1\).
Choose \(j\in\{1,2,3\}\setminus\{g_S(\alpha)\}\) and put \(v:=\sigma_j^{(\alpha)}\).
Then \(v s_\alpha v=-s_\alpha\) and \(v e_\pm v=e_\mp\), while \(v\) commutes with every \(s_\beta\) for \(\beta\ne\alpha\).
For \(x\in D_S\) set
\[
x_\pm:=e_\pm x+v e_\pm x v=e_\pm x+e_\mp v x v.
\]
As \(e_\pm x_\pm=e_\pm x\), we have \(x=e_+x_++e_-x_-\). This is the desired decomposition with \(F =\{\alpha\}\). Indeed, first suppose that \(x=f(s_\alpha,s_{\beta_1},\dots,s_{\beta_m})\) for a polynomial \(f\) and indices \(\beta_1,\dots,\beta_m\in S\setminus\{\alpha\}\).
Since \(v^2=1\), we have \(v x v=f(-s_\alpha,s_{\beta_1},\dots,s_{\beta_m})\).
As \(s_\alpha e_\pm=\pm e_\pm\), it follows that
\[
\begin{aligned}
x_\pm &= e_\pm f(\pm1,s_{\beta_1},\dots,s_{\beta_m})+e_\mp f(\pm1,s_{\beta_1},\dots,s_{\beta_m}) \\
&= f(\pm1,s_{\beta_1},\dots,s_{\beta_m})\in D_{S,\{\alpha\}}.
\end{aligned}
\]
Since the polynomials in \((s_\beta)_{\beta\in S}\) form a unital \(*\)-subalgebra whose weak operator closure is \(D_S\), and the maps \(x\mapsto x_\pm\) are continuous in the weak operator topology, we have \(x_\pm\in D_{S,\{\alpha\}}\) for every \(x\in D_S\).
If \(x\) is a projection, then \(e_\pm x\) and \(v e_\pm x v\) are projections dominated by \(e_\pm\) and \(e_\mp\), respectively.
Their sum \(x_\pm\) is therefore a projection.

Repeating the decomposition \(x=e_+x_++e_-x_-\) for the remaining indices in \(S\cap F\) gives the desired sum. If \(x\) is a projection, then the coefficients in \(B_F\) are products of commuting projections from distinct tensor factors.
\end{proof}

\begin{lemma}\label{lem:af}
If the labelings \(g_S\) satisfy condition~\textup{(C1)}, then \(A\) is an AF-algebra.
\end{lemma}

\begin{proof}
Consider the algebras \(C^*(B_{F_0}\cup X)\), where \(F_0\subset\omega_1\) is finite and \(X\) is a finite set of projections from \(\bigcup_{S\in\mathcal S}D_S\).
These algebras form a directed family under inclusion.
The norm closure of their union contains \(B\) by construction.
It also contains every \(D_S\), since the projections in \(D_S\) span a norm-dense subspace of \(D_S\) by the spectral theorem.
It remains to prove that each \(C^*(B_{F_0}\cup X)\) is finite-dimensional.

Fix such \(F_0\) and \(X\).
If \(X=\varnothing\), then \(C^*(B_{F_0}\cup X)=B_{F_0}\) is finite-dimensional.
Otherwise write \(X=\{r_1,\dots,r_N\}\).
For each \(i\in\{1,\dots,N\}\), choose \(S_i\in\mathcal S\) with \(r_i\in D_{S_i}\).
Enlarge \(F_0\) by adjoining, for all \(1\leq i<j\leq N\), the indices in \(S_i\cap S_j\) at which \(g_{S_i}\) and \(g_{S_j}\) differ.
The resulting set \(F\) is finite by condition~(C1).
For each \(i\in\{1,\dots,N\}\), the generators of \(D_{S_i,F}\) lie in tensor factors with indices outside \(F\), so the elements of \(D_{S_i,F}\) commute with the elements of \(B_F\).
Moreover, for all \(i,j\in\{1,\dots,N\}\), the labelings \(g_{S_i}\) and \(g_{S_j}\) coincide on \((S_i\cap S_j)\setminus F\).
Each generator of \(D_{S_i,F}\) therefore either belongs to the abelian algebra \(D_{S_j}\) or lies in a tensor factor with index outside \(S_j\), so the elements of \(D_{S_i,F}\) commute with the elements of \(D_{S_j}\).

By Lemma~\ref{lem:split}, for each \(i\in\{1,\dots,N\}\) we can write \(r_i=\sum_{k=1}^{m_i}b_{i,k}q_{i,k}\), where \(b_{i,k}\in B_F\) and each \(q_{i,k}\) is a projection in \(D_{S_i,F}\).
Since \(D_{S_j,F}\subseteq D_{S_j}\) for every \(j\in\{1,\dots,N\}\), the projections \(q_{i,k}\) pairwise commute, so their products span a finite-dimensional abelian \(C^*\)-algebra \(E\) containing \(1\) as the empty product.
Since the elements of \(E\) commute with the elements of \(B_F\), the products \(be\) with \(b\in B_F\) and \(e\in E\) span a finite-dimensional \(C^*\)-algebra containing \(C^*(B_{F_0}\cup X)\).
\end{proof}

\section{Restriction of faithful irreducible representations to \texorpdfstring{\(B\)}{B}}\label{sec:normalizers}

The aim of this section is to prove that under condition~(C1) every faithful irreducible representation of \(A\) restricts to an irreducible representation of \(B\).
The key step is to show that on the unit ball of each \(D_S\) any such representation is continuous with respect to the weak operator topologies (Lemma~\ref{lem:normal}).
To this end, we first establish a suitable decomposition of \(A\).

For \(S\in\mathcal S\), let \(G_S\) be the group generated by the unitaries \(\sigma_j^{(\alpha)}\) with \(\alpha\in S\) and \(j\in\{1,2,3\}\), and let \(C_S:=A\cap D_S'\) be the \emph{relative commutant} of \(D_S\) in \(A\).

\begin{lemma}\label{lem:decomposition}
Suppose that condition~\textup{(C1)} holds.
Then for every \(S\in\mathcal S\) we have
\begin{equation}\label{eq:dense}
A=\overline{\operatorname{span}}^{\,\|\cdot\|}\{uc:u\in G_S,\ c\in C_S\}.
\end{equation}
\end{lemma}

\begin{proof}
Fix \(S\in\mathcal S\), and denote by \(A_0\) the right-hand side of~\eqref{eq:dense}.
We first show that \(A_0\) is a \(C^*\)-subalgebra of \(A\).
For \(\alpha,\beta\in S\) and \(j\in\{1,2,3\}\) we have \(\sigma_j^{(\alpha)}\sigma_{g_S(\beta)}^{(\beta)}\sigma_j^{(\alpha)}=\pm\sigma_{g_S(\beta)}^{(\beta)}\).
Since \(x\mapsto uxu^*\) preserves weak operator closures for every unitary \(u\), it follows that \(uD_Su^*=D_S\) for every \(u\in G_S\).
Moreover, every \(u\in G_S\) is a unitary in \(B\subseteq A\), so \(uAu^*=A\).
Hence \(uC_Su^*=C_S\) and \(uC_S=C_Su\) for every \(u\in G_S\).
Thus the span in~\eqref{eq:dense} is a \(*\)-subalgebra of \(A\), and its norm closure \(A_0\) is a \(C^*\)-subalgebra of \(A\).

We next check that \(B\subseteq A_0\).
Since \(1\in G_S\cap C_S\), both \(G_S\) and \(C_S\) lie in \(A_0\).
For every \(\alpha<\omega_1\) and \(j\in\{1,2,3\}\), the element \(\sigma_j^{(\alpha)}\) belongs to \(G_S\) when \(\alpha\in S\) and to \(C_S\) when \(\alpha\notin S\), so \(\sigma_j^{(\alpha)}\in A_0\).
Together with \(1\), these elements generate \(B\), and hence \(B\subseteq A_0\).

Since \(A\) is generated by \(B\) and the algebras \(D_T\) (\(T\in\mathcal S\)), it remains to show that \(D_T\subseteq A_0\) for every \(T\in\mathcal S\).
Fix \(T\in\mathcal S\), and let \(F\subseteq S\cap T\) be a finite set from condition~(C1) such that the labelings \(g_S\) and \(g_T\) coincide on \((S\cap T)\setminus F\).
Then each generator of \(D_{T,F}\) either belongs to the abelian algebra \(D_S\) or lies in a tensor factor with index outside \(S\).
Thus the elements of \(D_{T,F}\) commute with the elements of \(D_S\), so \(D_{T,F}\subseteq C_S\subseteq A_0\).
Since \(B_F\subseteq B\subseteq A_0\) as well, Lemma~\ref{lem:split} implies \(D_T\subseteq C^*(B_F\cup D_{T,F})\subseteq A_0\).
Therefore \(A_0=A\).
\end{proof}

We now turn to faithful irreducible representations of \(A\).

\begin{lemma}\label{lem:normal}
Suppose that condition~\textup{(C1)} holds, and let \(\pi\colon A\to\mathcal B(\mathcal H_\pi)\) be a faithful irreducible representation.
For every \(S\in\mathcal S\), the restriction of \(\pi\) to the unit ball of \(D_S\) is continuous with respect to the weak operator topologies on \(\mathcal B(\mathcal H_\tau)\) and \(\mathcal B(\mathcal H_\pi)\).
\end{lemma}

\begin{proof}
Fix \(S\in\mathcal S\).
It suffices to check that for every unit vector \(\xi\in\mathcal H_\pi\) the restriction of \(\varphi_\xi\colon x\mapsto\langle\pi(x)\xi,\xi\rangle\) to the unit ball of \(D_S\) is continuous in the weak operator topology.
Since \(\pi\) is irreducible and nonzero, \(\pi(1)=1_{\mathcal H_\pi}\) \cite[2.3.2]{Dixm1977}, so each \(\varphi_\xi\) is a state on \(D_S\).
By \cite[III.2.1.4]{Blac2006}, it remains to show that each \(\varphi_\xi\) is additive over arbitrary families of mutually orthogonal projections in \(D_S\).

Let \((d_i)_{i\in I}\) be a family of mutually orthogonal projections in \(D_S\) with sum \(d\).
To obtain \(\varphi_\xi(d)=\sum_{i\in I}\varphi_\xi(d_i)\) for every unit vector \(\xi\in\mathcal H_\pi\), it suffices to prove that \(\pi(d)=\sum_{i\in I}\pi(d_i)\), where both sums are strong operator limits of finite partial sums.
Since \(d\) dominates every finite partial sum, \(\pi(d)\geq\sum_{i\in I}\pi(d_i)\).
Suppose for a contradiction that \(\pi(d)\ne\sum_{i\in I}\pi(d_i)\).
We shall construct a projection \(q\in D_S\) with \(\tau(q)<1\) and \(\pi(q)=\pi(1)\), contradicting the faithfulness of \(\pi\).

First, choose a unit vector \(\eta\) in the range of \(\pi(d)\) orthogonal to the range of \(\pi(d_i)\) for every \(i\in I\).
For every finite \(J\subseteq I\), the projection \(r_J:=d-\sum_{i\in J}d_i\in D_S\) satisfies \(\pi(r_J)\eta=\eta\).
By \cite[III.3.1.2 and~III.2.1.2]{Blac2006}, the trace \(\tau\) on \(B''\) is normal, that is, it preserves suprema of bounded increasing nets of positive elements.
Therefore, since the finite partial sums of \(\sum_{i\in I}d_i\) increase to \(d\), we have \(\inf\{\tau(r_J):J\subseteq I\text{ finite}\}=0\).

Since \(\pi\) is irreducible, equality~\eqref{eq:dense} implies that the vectors \(\pi(uc)\eta\) with \(u\in G_S\) and \(c\in C_S\) span a dense subspace of \(\mathcal H_\pi\).
The set \(S\) is countably infinite, and so is \(G_S\); enumerate \(G_S\) as \((u_j)_{j\in\mathbb N}\).
For each \(j\in\mathbb N\), choose a finite \(J_j\subseteq I\) such that \(e_j:=r_{J_j}\) satisfies \(\tau(e_j)<2^{-j-1}\).
As shown at the beginning of the proof of Lemma~\ref{lem:decomposition}, \(u_jD_Su_j^*=D_S\), so the projections \(h_j:=u_j e_j u_j^*\) belong to \(D_S\).
By \cite[I.9.2.1(ii)]{Blac2006}, their suprema \(q_n:=\bigvee_{j=1}^n h_j\) (\(n\geq1\)) and \(q:=\bigvee_{j\geq1}h_j\) also belong to \(D_S\).

We verify that \(\tau(q)<1\) and \(\pi(q)=\pi(1)\).
The sequence \((q_n)\) increases to \(q\).
Because \(D_S\) is abelian, the projections \(h_j\) commute; using \(p\vee r=p+r-pr\leq p+r\) for commuting projections \(p\) and \(r\), we obtain \(q_n\leq\sum_{j=1}^n h_j\).
As \(\tau\) is normal and tracial,
\[
\tau(q)=\lim_{n\to\infty}\tau(q_n)\leq\sum_{j\geq1}\tau(h_j)=\sum_{j\geq1}\tau(e_j)\leq1/2<1.
\]
On the other hand, for each \(j\in\mathbb N\) and each \(c\in C_S\) we have \(e_j c=c e_j\), so
\[
\pi(h_j)\pi(u_j c)\eta
=\pi(u_j c)\pi(e_j)\eta
=\pi(u_j c)\eta.
\]
Since \(q\geq h_j\), we have \(qh_j=h_j\), and hence \(\pi(q)\pi(u_j c)\eta=\pi(q)\pi(h_j)\pi(u_j c)\eta=\pi(u_j c)\eta\).
As \((u_j)_{j\in\mathbb N}\) enumerates \(G_S\), the operator \(\pi(q)\) fixes every vector \(\pi(uc)\eta\) with \(u\in G_S\) and \(c\in C_S\).
These vectors span a dense subspace of \(\mathcal H_\pi\), so by linearity and continuity \(\pi(q)=1_{\mathcal H_\pi}=\pi(1)\).
Since \(\tau(q)<1=\tau(1)\), we have \(q\ne1\), contradicting the faithfulness of \(\pi\).
Hence \(\pi(d)=\sum_{i\in I}\pi(d_i)\), completing the proof.
\end{proof}

\begin{lemma}\label{lem:restriction}
Suppose that condition~\textup{(C1)} holds, and let \(\pi\colon A\to\mathcal B(\mathcal H_\pi)\) be a faithful irreducible representation.
Then \(\pi(B)''=\mathcal B(\mathcal H_\pi)\), so the restriction \(\pi|_B\) is irreducible.
\end{lemma}

\begin{proof}
To prove \(\pi(B)''=\mathcal B(\mathcal H_\pi)\), it suffices to show that \(\pi(D_S)\subseteq\pi(B)''\) for every \(S\in\mathcal S\).
Indeed, in that case \(\pi(B)''\) contains both \(\pi(B)\) and every \(\pi(D_S)\).
Since \(A\) is generated by \(B\) and the algebras \(D_S\), the \(C^*\)-algebra \(\pi(B)''\) then contains \(\pi(A)\) and hence its bicommutant \(\pi(A)''\), which equals \(\mathcal B(\mathcal H_\pi)\) by irreducibility of \(\pi\) \cite[2.3.1]{Dixm1977}.

Fix \(S\in\mathcal S\).
Since \(B\cap D_S\) contains the generators of \(D_S\), its weak operator closure is \(D_S\).
By Kaplansky's density theorem \cite[I.9.1.3]{Blac2006}, the unit ball of \(B\cap D_S\) is dense in the unit ball of \(D_S\) in the strong, and hence in the weak, operator topology.
By Lemma~\ref{lem:normal}, \(\pi\) maps the unit ball of \(D_S\) into the weak operator closure of \(\pi(B)\), which equals \(\pi(B)''\) since \(\pi(1)=1_{\mathcal H_\pi}\).
Hence \(\pi(D_S)\subseteq\pi(B)''\) by scaling.
\end{proof}

\section{Condition~(C2) and absence of faithful irreducible representations}\label{sec:irred}

Let \(\mathcal P\) be the set of all maps \(p\colon F\to\{1,2,3\}\) defined on finite subsets \(F\subset\omega_1\).
To each \(p\in\mathcal P\) we associate the \emph{Pauli word}
\[
w_p:=\prod_{\alpha\in\operatorname{dom}p}\sigma_{p(\alpha)}^{(\alpha)}\in B,
\]
where the empty product is defined to be \(1\).
Consider a second condition on the labelings \(g_S\).\nopagebreak
\begin{itemize}[leftmargin=*,align=left]
\item[\textup{\textbf{(C2)}}] For every uncountable set of Pauli words, there is an \(S\in\mathcal{S}\) such that \(D_S\) contains infinitely many of them.
\end{itemize}
We shall prove that under conditions~(C1) and~(C2) the algebra \(A\) admits no faithful irreducible representation.

Note that each Pauli word is a self-adjoint unitary, since its factors are commuting self-adjoint unitaries.
Moreover, for each finite \(F\subset\omega_1\), the words \(w_p\) with \(\operatorname{dom}p\subseteq F\) form a basis of \(B_F\), as they are the elementary tensors formed from the basis \(1,\sigma_1,\sigma_2,\sigma_3\) of \(M_2(\mathbb C)\).
In particular, distinct maps in \(\mathcal P\) define distinct Pauli words, and the linear span of all Pauli words is norm-dense in \(B\).

\begin{lemma}\label{lem:support}
Suppose that condition~\textup{(C2)} holds.
Let \(\varphi\) be a state on \(A\) whose restriction to the unit ball of \(D_S\) is continuous in the weak operator topology for every \(S\in\mathcal S\).
Then \(\varphi\) vanishes on all but countably many Pauli words.
\end{lemma}

\begin{proof}
Suppose for a contradiction that \(\varphi\) is nonzero on uncountably many Pauli words.
Then for some \(n\in\mathbb N\) uncountably many words \(w\) satisfy \(|\varphi(w)|\geq 1/n\).
By condition~(C2), for some \(S\in\mathcal S\) we can choose distinct maps \(p_k\in\mathcal P\) (\(k\in\mathbb N\)) such that \(w_{p_k}\in D_S\) and \(|\varphi(w_{p_k})|\geq 1/n\).
Each \(w_{p_k}\) is unitary and hence lies in the unit ball of \(D_S\).
By continuity of \(\varphi\) on this unit ball, to obtain \(\varphi(w_{p_k})\to0\) and reach a contradiction we need only show that \(w_{p_k}\to0\) in the weak operator topology on \(\mathcal B(\mathcal H_\tau)\).

Recall from Section~\ref{sec:algebra} that \(\Omega\in\mathcal H_\tau\) is the cyclic unit vector for \(\tau\), so \(B\Omega\) is dense in \(\mathcal H_\tau\) and \(\langle x\Omega,\Omega\rangle=\tau(x)\) for \(x\in B\).
Since the Pauli words span a norm-dense subspace of \(B\), the vectors \(w_q\Omega\) (\(q\in\mathcal P\)) span a dense subspace of \(\mathcal H_\tau\).
As \(\|w_{p_k}\|=1\) for every \(k\in\mathbb N\), it therefore suffices to verify that \(\langle w_{p_k}w_q\Omega,w_r\Omega\rangle\to0\) for all \(q,r\in\mathcal P\).

Fix \(q,r\in\mathcal P\) and put \(F:=\operatorname{dom}q\cup\operatorname{dom}r\).
Since \(F\) is finite, only finitely many maps \(p\in\mathcal P\) satisfy \(\operatorname{dom}p\subseteq F\), so for every sufficiently large \(k\) we can choose \(\alpha\in\operatorname{dom}p_k\setminus F\).
Set \(G:=F\cup\operatorname{dom}p_k\).
In \(B_G=\bigotimes_{\beta\in G}M_2(\mathbb C)\), the words \(w_r\), \(w_{p_k}\), and \(w_q\) are elementary tensors, and at index \(\alpha\) their factors are \(1\), \(\sigma_{p_k(\alpha)}\), and \(1\), respectively.
Their product \(w_r^*w_{p_k}w_q=w_r w_{p_k}w_q\) is therefore an elementary tensor \(\bigotimes_{\beta\in G}x_\beta\) with \(x_\alpha=\sigma_{p_k(\alpha)}\).
Since \(\tau|_{B_G}=\tau_G=\bigotimes_{\beta\in G}\operatorname{tr}_2\) and \(\operatorname{tr}_2(\sigma_{p_k(\alpha)})=0\), for every sufficiently large \(k\) we obtain
\[
\langle w_{p_k}w_q\Omega,w_r\Omega\rangle
=\langle w_r^*w_{p_k}w_q\Omega,\Omega\rangle
=\tau_G(w_r w_{p_k}w_q)
=\prod_{\beta\in G}\operatorname{tr}_2(x_\beta)
=0. 
\]
This completes the proof.
\end{proof}

\begin{lemma}\label{lem:no-irred}
If the labelings \(g_S\) satisfy conditions~\textup{(C1)} and~\textup{(C2)}, then every irreducible representation of \(A\) has nonzero kernel.
\end{lemma}

\begin{proof}
Suppose for a contradiction that \(\pi\colon A\to\mathcal B(\mathcal H_\pi)\) is a faithful irreducible representation.
By Lemma~\ref{lem:restriction}, \(\pi(B)''=\mathcal B(\mathcal H_\pi)\).
It suffices to find two orthogonal unit vectors \(\xi,\eta\in\mathcal H_\pi\) inducing the same state on \(\pi(B)\).
Indeed, since \(\pi(B)\) is weak operator dense in \(\pi(B)''=\mathcal B(\mathcal H_\pi)\), weak operator continuity then implies that the two vector states coincide on \(\mathcal B(\mathcal H_\pi)\), which is impossible.

Fix a unit vector \(\xi\in\mathcal{H}_\pi\) and put \(\varphi(a):=\langle\pi(a)\xi,\xi\rangle\) for \(a\in A\).
By Lemma~\ref{lem:normal}, for every \(S\in\mathcal S\) the restriction of \(\varphi\) to the unit ball of \(D_S\) is continuous in the weak operator topology.
It follows from Lemma~\ref{lem:support} that the set \(\mathcal P_\varphi:=\{p\in\mathcal P:\varphi(w_p)\ne 0\}\) is countable.
Since \(\operatorname{dom}p\) is finite for every \(p\in\mathcal P\), the union \(\bigcup_{p\in\mathcal P_\varphi}\operatorname{dom}p\) is countable, so we can choose \(\alpha<\omega_1\) outside this union.
Then \(\varphi(w_p)=0\) for every \(p\in\mathcal P\) with \(\alpha\in\operatorname{dom}p\).
In particular, for \(v:=\sigma_1^{(\alpha)}\) we have \(\langle\pi(v)\xi,\xi\rangle=\varphi(v)=0\).
Since \(v\) is a self-adjoint unitary, \(\eta:=\pi(v)\xi\) is a unit vector orthogonal to \(\xi\).

It remains to show that \(\xi\) and \(\eta\) induce the same state on \(\pi(B)\).
Let \(p\in\mathcal P\).
If \(\alpha\notin\operatorname{dom}p\), then \(v\) commutes with \(w_p\), so \(vw_pv=w_p\).
If \(\alpha\in\operatorname{dom}p\), then \(vw_pv=\pm w_p\) and \(\varphi(w_p)=0\).
Hence \(\varphi(vw_pv)=\varphi(w_p)\) for every \(p\in\mathcal P\).
Since the Pauli words span a norm-dense subspace of \(B\), for every \(b\in B\) we have
\[
\langle\pi(b)\eta,\eta\rangle=\varphi(vbv)=\varphi(b)=\langle\pi(b)\xi,\xi\rangle,
\]
which proves the lemma.
\end{proof}

\section{Construction of the labelings \texorpdfstring{\(g_S\)}{g\_S} and proof of \texorpdfstring{Theorem~\ref*{thm:main}}{Theorem 1}}\label{sec:comb}

To complete the proof of Theorem~\ref{thm:main}, it remains to construct labelings \(g_S\) satisfying conditions~(C1) and~(C2).
Recall that each \(S\in\mathcal S\) is a countable subset of \(\omega_1\), so \(\sup S<\omega_1\).
Given a sequence \((f_n)_{n\in\mathbb N}\) of functions from \(\omega_1\) to \(\{1,2,3\}\) and a partition \((L_n)_{n\in\mathbb N}\) of \(\omega_1\), we can define a labeling \(g_S\) for each \(S\in\mathcal S\) by
\begin{equation}\label{eq:labeling}
g_S := f_n|_S \qquad \text{if } \sup S \in L_n.
\end{equation}
We see immediately that these labelings satisfy condition~(C1).
Indeed, let \(S,T\in\mathcal S\).
If \(\sup S=\sup T\), then \(g_S\) and \(g_T\) are restrictions of the same \(f_n\) and coincide on \(S\cap T\).
If the suprema differ, we may assume that \(\sup S<\sup T\).
Since \(T\) contains an element above \(\sup S\) and has order type \(\omega\), only finitely many elements of \(T\) are at most \(\sup S\), so \(S\cap T\) is finite.

To satisfy condition~(C2) as well, we construct suitable \((f_n)_{n\in\mathbb N}\) and \((L_n)_{n\in\mathbb N}\) in the next two lemmas, which we shall prove only after deducing Theorem~\ref{thm:main}.
Recall that the Pauli words are indexed by the set \(\mathcal P\) of all maps \(p\colon F\to\{1,2,3\}\) defined on finite subsets \(F\subset\omega_1\).

\begin{lemma}\label{lem:extensions}
There is a sequence \((f_n)_{n\in\mathbb N}\) of functions from \(\omega_1\) to \(\{1,2,3\}\) such that every \(p\in\mathcal P\) is a restriction of some \(f_n\).
\end{lemma}

\begin{lemma}\label{lem:domains}
There is a partition \((L_n)_{n\in\mathbb N}\) of \(\omega_1\) with the following property.
For every \(n\in\mathbb N\) and every uncountable family \(\mathcal F\) of finite subsets of \(\omega_1\), there is an \(S\in\mathcal S\) such that \(\sup S\in L_n\) and infinitely many members of \(\mathcal F\) are subsets of \(S\).
\end{lemma}

\begin{proof}[Proof of Theorem~\ref{thm:main}]
Choose \((f_n)_{n\in\mathbb N}\) and \((L_n)_{n\in\mathbb N}\) as in Lemmas~\ref{lem:extensions} and~\ref{lem:domains}, respectively, define the labelings \(g_S\) by~\eqref{eq:labeling}, and form the unital \(C^*\)-algebra \(A\) of Section~\ref{sec:algebra}.
By Lemma~\ref{lem:factor}, the GNS representation of \(A\) induced by \(\tau|_A\) is a faithful factor representation, so \(\{0\}\in\operatorname{Fac}A\).
As shown above, the labelings \(g_S\) satisfy condition~(C1) of Section~\ref{sec:af}, and hence \(A\) is an AF-algebra by Lemma~\ref{lem:af}.
By Lemma~\ref{lem:no-irred}, to conclude that \(\{0\}\notin\operatorname{Prim}A\) it remains to verify condition~(C2) of Section~\ref{sec:irred}.

Let \(\mathcal{P}_0\subseteq\mathcal{P}\) be the set of maps indexing a given uncountable set of Pauli words.
By Lemma~\ref{lem:extensions}, each \(p\in\mathcal P_0\) is a restriction of some \(f_n\).
We can therefore choose \(n\in\mathbb N\) such that the set \(\mathcal P_1:=\{p\in\mathcal P_0:f_n|_{\operatorname{dom}p}=p\}\) is uncountable.
Distinct maps in \(\mathcal P_1\) have distinct domains, so the family \(\{\operatorname{dom}p:p\in\mathcal P_1\}\) is uncountable.
By Lemma~\ref{lem:domains}, there is an \(S\in\mathcal S\) with \(\sup S\in L_n\) such that \(\operatorname{dom}p\subseteq S\) for infinitely many \(p\in\mathcal P_1\).
By definition~\eqref{eq:labeling}, \(g_S=f_n|_S\) extends each such \(p\), so the corresponding words \(w_p\) belong to \(D_S\).
Thus condition~(C2) holds, completing the proof.
\end{proof}

\begin{proof}[Proof of Lemma~\ref{lem:extensions}]
Since \(\aleph_1 \le 2^{\aleph_0}\), we can fix an injection \(\iota \colon \omega_1 \to \{0,1\}^{\mathbb{N}}\).
For each \(m\in\mathbb N\) and \(\alpha<\omega_1\), let \(\iota_m(\alpha)\in\{0,1\}^m\) denote the first \(m\) coordinates of \(\iota(\alpha)\).
Since for each \(m\in\mathbb N\) there are only finitely many maps \(h\colon\{0,1\}^m\to\{1,2,3\}\), as \(m\) ranges over \(\mathbb N\) we obtain countably many compositions \(h\circ\iota_m\colon\omega_1\to\{1,2,3\}\), which we list as a sequence \((f_n)_{n\in\mathbb N}\).

To verify that this sequence has the required property, let \(p\in\mathcal P\).
Since \(\iota\) is injective and \(\operatorname{dom}p\) is finite, we can choose \(m\in\mathbb N\) so large that the tuples \(\iota_m(\alpha)\) are distinct for different \(\alpha\in\operatorname{dom}p\).
Set \(h(\iota_m(\alpha)):=p(\alpha)\) for each \(\alpha\in\operatorname{dom}p\), and define \(h\) arbitrarily on the rest of \(\{0,1\}^m\).
Then \(h\circ\iota_m\) belongs to the sequence \((f_n)_{n\in\mathbb N}\) and extends \(p\), which completes the proof.

We remark that a sequence in \(\{1,2,3\}^{\omega_1}\) has the required property if and only if it is dense in the product topology, so Lemma~\ref{lem:extensions} is a special case of the Hewitt--Marczewski--Pondiczery theorem \cite[Theorem~2.3.15]{Enge1989}.
\end{proof}

\begin{proof}[Proof of Lemma~\ref{lem:domains}]
A subset of \(\omega_1\) is called \emph{closed} if it contains the supremum of every strictly increasing sequence of its elements (equivalently, if it is closed in the order topology), \emph{unbounded} if it contains ordinals above every \(\beta<\omega_1\), and \emph{stationary} if it has nonempty intersection with every closed unbounded subset of \(\omega_1\).
By Solovay's theorem \cite[Theorem~8.10]{Jech2003}, \(\omega_1\) is the disjoint union of \(\aleph_1\) stationary sets.
Choose a sequence \((K_n)_{n\in\mathbb N}\) of distinct sets among them, and put \(L_1:=\omega_1\setminus\bigcup_{n\geq2}K_n\) and \(L_n:=K_n\) for \(n\geq2\).
Since the sets \(K_n\) are pairwise disjoint and \(L_1\) contains the stationary set \(K_1\), we obtain a partition \((L_n)_{n\in\mathbb N}\) of \(\omega_1\) into stationary sets.

To verify that this partition has the required property, fix \(n\in\mathbb N\) and an uncountable family \(\mathcal F\) of finite subsets of \(\omega_1\).
We shall define a subfamily \(\mathcal S_0\subseteq\mathcal S\) such that every \(S\in\mathcal S_0\) contains infinitely many members of \(\mathcal F\) as subsets and the set \(C:=\{\sup S:S\in\mathcal S_0\}\) is closed and unbounded in \(\omega_1\).
Once this is shown, \(L_n\cap C\) is nonempty because \(L_n\) is stationary.
By definition of \(C\), any \(\theta\in L_n\cap C\) equals \(\sup S\) for some \(S\in\mathcal S_0\), and this \(S\) satisfies \(\sup S\in L_n\) and contains infinitely many members of \(\mathcal F\).

To define \(\mathcal S_0\), apply the \(\Delta\)-system lemma \cite[Theorem~9.18]{Jech2003} to obtain an uncountable subfamily \(\mathcal F_0\subseteq\mathcal F\) in which every two distinct members have the same finite intersection \(R\).
Put \(\mathcal E:=\{F\setminus R:F\in\mathcal F_0,\ F\ne R\}\).
Then \(\mathcal E\) is an uncountable family of pairwise disjoint nonempty finite sets, and \(R\cup E\in\mathcal F_0\subseteq\mathcal F\) for every \(E\in\mathcal E\).
For finite sets of ordinals \(E\) and \(E'\), write \(E<E'\) if every element of \(E\) is less than every element of \(E'\).
Let \(\mathcal S_0\) be the family of all subsets \(S\subset\omega_1\) such that
\[
S=R\cup\bigcup_{k\geq1}E_k
\]
for some sequence \((E_k)_{k\in\mathbb N}\) in \(\mathcal E\) satisfying \(R<E_1<E_2<\cdots\).
Since \(R\) is finite and the sets \(E_k\) are nonempty and finite, each \(S\in\mathcal S_0\) has order type \(\omega\) and hence belongs to \(\mathcal S\).
Moreover, each such \(S\) contains the distinct members \(R\cup E_k\) (\(k\in\mathbb N\)) of \(\mathcal F\).

It remains to prove that \(C=\{\sup S:S\in\mathcal S_0\}\) is unbounded (which in particular shows that \(\mathcal S_0\) is nonempty) and closed.
To see that \(C\) is unbounded, note that for every \(\gamma<\omega_1\) the interval \([0,\gamma]\) is countable and hence intersects only countably many of the pairwise disjoint sets in \(\mathcal E\).
Since \(\mathcal E\) is uncountable, we can always find \(E\in\mathcal E\) whose elements all exceed \(\gamma\).
Given \(\beta<\omega_1\), we can therefore choose a sequence \((E_k)_{k\in\mathbb N}\) in \(\mathcal E\) recursively so that \(R\cup\{\beta\}<E_1<E_2<\cdots\).
Then \(S:=R\cup\bigcup_{k\geq1}E_k\) belongs to \(\mathcal S_0\) and satisfies \(\sup S>\beta\), so \(C\) is unbounded.

To prove that \(C\) is closed, let \(\theta_1<\theta_2<\cdots\) be a sequence in \(C\) with supremum \(\theta\).
We shall obtain a set \(R\cup\bigcup_{k\geq1}H_k\) in \(\mathcal S_0\) with supremum \(\theta\) by choosing, for each \(k\in\mathbb N\), a set \(H_k\in\mathcal E\) whose elements lie strictly between \(\theta_k\) and \(\theta_{k+1}\).
Fix \(k\in\mathbb N\) and choose \(S_{k+1}=R\cup\bigcup_{m\geq1}E_m\in\mathcal S_0\) with \(\sup S_{k+1}=\theta_{k+1}\).
Because \(R<E_1<E_2<\cdots\), we have \(\max E_m<\min E_{m+1}\) for all \(m\in\mathbb N\), and thus \(\sup_{m\geq1}\min E_m=\sup S_{k+1}=\theta_{k+1} > \theta_k\).
Choose \(m\in\mathbb N\) with \(\theta_k<\min E_m\).
Setting \(H_k:=E_m\in\mathcal E\), we have \(R<H_k\) and
\[
\theta_k<\min H_k\leq\max H_k<\min E_{m+1}\leq\theta_{k+1}.
\]
It follows that \(R<H_1<H_2<\cdots\), so \(R\cup\bigcup_{k\geq1}H_k\) belongs to \(\mathcal S_0\).
Moreover, \(\sup\big(R\cup\bigcup_{k\geq1}H_k\big)=\theta\), and hence \(\theta\in C\).
\end{proof}

\end{document}